\documentclass[12pt,reqno]{amsart} 

\usepackage{mathrsfs,amsfonts,amsthm,amsmath,amssymb,thmtools} 
\usepackage[dvipsnames]{xcolor} 

\usepackage{enumitem}                
\usepackage{lineno}                 

\usepackage[numbers,sort&compress]{natbib}  

\usepackage{graphics}
\usepackage{graphicx}   
\graphicspath{{images/}} 
\usepackage{subfig}     
\usepackage{rotating}

\usepackage[hyperindex, pdfencoding = auto, psdextra, bookmarksdepth = 4]{hyperref}  
\hypersetup{
    bookmarksopen      = true,
    bookmarksopenlevel = 1,
    bookmarksnumbered  = true,
    pdftitle    = {},
    pdfauthor   = {},
    linktoc     = page,
    anchorcolor = green,
    colorlinks  = true,        
    linkcolor   = black,
    citecolor   = blue,
    filecolor   = blue,
    urlcolor    = magenta,
}

\usepackage[capitalise, noabbrev, nameinlink]{cleveref}    

\theoremstyle{plain}

\newtheorem{theorem}{Theorem}[section]
\newtheorem{lemma}[theorem]{Lemma}

\newtheorem{proposition}[theorem]{Proposition}
\newtheorem{corollary}[theorem]{Corollary}

\theoremstyle{definition}   
\newtheorem{definition}[theorem]{Definition}

\newtheorem{example}[theorem]{Example}

\makeatletter
    \def\subsection{\@startsection{subsection}{2}%
    \z@{.5\linespacing\@plus.7\linespacing}{.3\linespacing}%
    {\normalfont\bfseries}}
\makeatother 

\makeatletter                                         
    \newcommand{\LeftEqNo}{\let\veqno\@@leqno}        
\makeatother

\numberwithin{equation}{section}                      

\begin{document}

\

\vspace{-2cm}

\title[Unique factorization theorems]
{Unique factorization theorems for free and tensor products of type $\mathrm{II}_1$ factors without separable masas}

\author{Minghui Ma}
\address{Minghui Ma, School of Mathematical Sciences, Dalian University of Technology, Dalian, 116024, China}
\email{minghuima@dlut.edu.cn}


\makeatletter
\@namedef{subjclassname@2020}{\textup{2020} Mathematics Subject Classification}
\makeatother

\begin{abstract}
In this paper, we prove unique factorization theorems for free and tensor products of certain nonseparable type $\mathrm{II}_1$ factors.
For arbitrary index sets, we show that free product decompositions into type $\mathrm{II}_1$ factors without separable masas are unique up to permutation and unitary conjugacy.
We also classify all finite tensor decompositions of finite tensor products of finite-index subfactors of factors with the Haar conjugacy property, that is, every two Haar unitaries are unitarily conjugate.
Both results apply to countably quantifier-free saturated type $\mathrm{II}_1$ factors, including ultrapowers of type $\mathrm{II}_1$ factors.
\end{abstract}

\maketitle

\section{Introduction}

Kadison's second problem in his 1967 list \cite{Ge-03} asks whether free group factors are isomorphic for different numbers of generators.
Voiculescu \cite{Voiculescu-90} used free probability theory to obtain compression formulas, such as $\mathcal L(\mathbb F_2)\cong M_2(\mathbb C)\otimes\mathcal L(\mathbb F_5)$.
Building on this theory, Dykema \cite{Dykema-94} and R\u{a}dulescu \cite{Radulescu-94} introduced the interpolated free group factors $\mathcal L(\mathbb F_r)$ for $1<r<\infty$ and proved that these factors are either all isomorphic or pairwise nonisomorphic.
Since $\mathcal L(\mathbb F_n)\cong\mathcal L(\mathbb Z)^{*n}$, Kadison's second question concerns the free powers of a separable diffuse abelian von Neumann algebra.
Boutonnet, Drimbe, Ioana, and Popa \cite{BDIP-24} studied the corresponding nonseparable problem and proved that the free powers $\mathcal A^{*n}$ for $2\leqslant n\leqslant\infty$ are pairwise nonisomorphic whenever $\mathcal A$ is a nonseparable diffuse abelian von Neumann algebra.

A complementary direction concerns the recovery of individual free-product components under structural hypotheses.
Ozawa \cite{Ozawa-06} proved a Kurosh-type rigidity theorem for finite free products of semiexact nonamenable nonprime type $\mathrm{II}_1$ factors with separable predual.
Ioana, Peterson, and Popa \cite{IPP-08} subsequently established Bass--Serre rigidity for free products of weakly rigid factors.
Peterson \cite{Peterson-09} extended these results using $L^2$-rigidity.
Chifan and Houdayer \cite{CH-10} obtained Bass--Serre rigidity and primeness results for amalgamated free products.
Later, Houdayer and Ueda \cite{HU-16} established Kurosh-type rigidity for a class of nonamenable factors with separable predual, allowing arbitrary index sets and type $\mathrm{III}$ components.

For a nonempty family $(\mathcal M_i,\tau_i)_{i\in I}$ of tracial von Neumann algebras, we denote their \emph{(tracial) free product} by $(\mathcal M,\tau)=*_{i\in I}(\mathcal M_i,\tau_i)$.
The algebra $\mathcal M$ is generated by trace-preserving unital copies of $(\mathcal M_i)_{i\in I}$, and
\begin{equation*}
	\tau(x_1x_2\cdots x_n)=0
\end{equation*}
whenever $x_k\in\mathcal M_{i_k}$, $\tau_{i_k}(x_k)=0$, and $i_k\ne i_{k+1}$.
When no confusion can arise, we write $\mathcal M=*_{i\in I}\mathcal M_i$ and denote by $\mathcal A^{*\kappa}$ the free product of $\kappa$ copies of $\mathcal A$, where $\kappa$ is a nonzero cardinal.
Our first theorem is the uniqueness of free-product factorization for type $\mathrm{II}_1$ factors without separable masas.

\begin{theorem}\label{thm free}
Let $(\mathcal M_i)_{i\in I}$ and $(\mathcal N_j)_{j\in J}$ be nonempty families of type $\mathrm{II}_1$ factors without separable masas.
Then for every isomorphism
\begin{equation*}
	\Phi\colon*_{i\in I}\mathcal M_i\to*_{j\in J}\mathcal N_j,
\end{equation*}
there exist a unique bijection $\sigma\colon I\to J$ and unitary operators $u_i\in\mathcal U(*_{j\in J}\mathcal N_j)$ such that
\begin{equation*}
	u_i\Phi(\mathcal M_i)u_i^*=\mathcal N_{\sigma(i)}\qquad(i\in I).
\end{equation*}
In particular, $|I|=|J|$ and $\mathcal M_i\cong\mathcal N_{\sigma(i)}$ for every $i\in I$.
\end{theorem}

By \cite[Proposition~4.11]{FHS-14-II} and \Cref{lemma saturation-masa}, ultraproducts of type $\mathrm{II}_1$ factors over free ultrafilters on $\mathbb N$ contain no separable masas.
Applying \Cref{thm free} to ultrapowers therefore answers Problem~50 in Kunnawalkam Elayavalli's list \cite{KE-26}, since isomorphic ultrapowers have elementarily equivalent base factors by \cite[Proposition~4.3]{FHS-14-II}.
In particular, for every type $\mathrm{II}_1$ factor $\mathcal M$ and every free ultrafilter $\omega$ on $\mathbb N$, we have
\begin{equation*}
	(\mathcal M^\omega)^{*\kappa}\ncong
	(\mathcal M^\omega)^{*\lambda}
\end{equation*}
whenever $\kappa$ and $\lambda$ are distinct nonzero cardinals.
The interested reader is referred to Ge and Hadwin \cite{GH-01} for a systematic treatment of ultraproducts of operator algebras.

Let $(\mathcal M,\tau)$ be a tracial von Neumann algebra.
It follows from \cite{BDIP-24} and \Cref{thm free} that $\mathcal M^{*2}\ncong\mathcal M^{*3}$ if either $\mathcal M$ is a nonseparable diffuse abelian von Neumann algebra or $\mathcal M$ is a type $\mathrm{II}_1$ factor without separable masas.
It is natural to ask whether the same conclusion holds when $p\mathcal Mp$ contains no separable masa for every nonzero projection $p\in\mathcal M$.
A counterexample is provided in \Cref{eg corner}.

In addition to free products, tensor products provide another construction of type $\mathrm{II}_1$ factors.
A type $\mathrm{II}_1$ factor is called \emph{prime} if it cannot be expressed as the tensor product of two type $\mathrm{II}_1$ factors.
Popa \cite{Popa-83} constructed prime type $\mathrm{II}_1$ factors with nonseparable predual, including the von Neumann algebras of free groups on uncountably many generators.
Ge \cite{Ge-96,Ge-98} subsequently used Voiculescu's free entropy to prove primeness of the separable free group factors, resolving the longstanding existence problem for separable prime type $\mathrm{II}_1$ factors.
Later, Ozawa \cite{Ozawa-04} introduced solidity and established primeness for nonamenable ICC hyperbolic group factors by $C^*$-algebraic methods.
Combining these methods with Popa's intertwining techniques, Ozawa and Popa \cite{OP-04} obtained unique prime factorization results for finite tensor products of factors from a broad class containing the free group factors, with uniqueness up to permutation, unitary conjugacy, and amplification.
Isono \cite{Isono-20} subsequently developed strong primeness as a framework for tensor factorization and the study of fundamental groups.
In the nonseparable setting, Fang, Ge, and Li \cite{FGL-06} proved primeness of $\mathcal R^\omega$ and the central sequence algebra $\mathcal R'\cap\mathcal R^\omega$, while Gao, Kunnawalkam Elayavalli, Patchell, and Tan \cite[Proposition~3.17\textup{(1)}]{GEPT-26} recorded, using Popa's results, that the Haar conjugacy property implies primeness.

A type $\mathrm{II}_1$ factor is said to have the \emph{Haar conjugacy property}, or \emph{property \textup{(HC)}}, if every two Haar unitary operators are unitarily conjugate.
Every type $\mathrm{II}_1$ factor with property \textup{(HC)} admits no separable masa; see \cite[Proposition~3.17\textup{(3)}]{GEPT-26}.
Our second theorem is the uniqueness of tensor-product factorization for finite-index subfactors of type $\mathrm{II}_1$ factors with property \textup{(HC)}.

\begin{theorem}\label{thm tensor}
Suppose that $\mathcal P_i$ is a type $\mathrm{II}_1$ factor with property \textup{(HC)} and $\mathcal M_i\subseteq\mathcal P_i$ is a subfactor of finite Jones index for $1\leqslant i\leqslant m$.
If $\{\mathcal N_j\}_{1\leqslant j\leqslant n}$ are type $\mathrm{II}_1$ factors such that
\begin{equation*}
	\bigotimes_{i=1}^m\mathcal M_i\cong\bigotimes_{j=1}^n\mathcal N_j,
\end{equation*}
then $n\leqslant m$ and there are a partition $\{1,2,\ldots,m\}=I_1\sqcup I_2\sqcup\cdots\sqcup I_n$ into nonempty sets and positive scalars $\{\lambda_j\}_{j=1}^n$ such that
\begin{equation*}
	\mathcal M_{I_j}=\bigotimes_{i\in I_j}\mathcal M_i,
	\qquad
	\mathcal N_j\cong\mathcal M_{I_j}^{\lambda_j}\quad(1\leqslant j\leqslant n),
	\qquad
	\prod_{j=1}^n\lambda_j=1.
\end{equation*}
\end{theorem}

If each $\mathcal N_j$ is prime, then $n=m$ and there exist a permutation $\sigma$ of $\{1,2,\ldots,m\}$ and positive scalars $\{\lambda_j\}_{j=1}^n$  with product $1$ such that $\mathcal N_j\cong\mathcal M_{\sigma(j)}^{\lambda_j}$ for $1\leqslant j\leqslant m$.
By \cite[Lemma~5.4]{FV-26}, every countably quantifier-free saturated type $\mathrm{II}_1$ factor has property \textup{(HC)}.
In particular, ultraproducts of type $\mathrm{II}_1$ factors over free ultrafilters on $\mathbb N$ have property \textup{(HC)} by \cite[Proposition~4.11]{FHS-14-II}.
See \cite[Corollary~3.4]{Sherman-09} for ultrapowers.
As an application, for every type $\mathrm{II}_1$ factor $\mathcal M$ and every free ultrafilter $\omega$ on $\mathbb N$, we have
\begin{equation*}
	(\mathcal M^\omega)^{\otimes m}\ncong(\mathcal M^\omega)^{\otimes n}
\end{equation*}
whenever $m$ and $n$ are distinct positive integers.

\section{The free product factorization}

We will prove \Cref{thm free} in this section.
The following lemma provides a sufficient condition for a type $\mathrm{II}_1$ factor to have no separable masas.
By \cite[Proposition~4.11]{FHS-14-II}, it applies to ultraproducts of type $\mathrm{II}_1$ factors over free ultrafilters on $\mathbb N$.
For these ultraproducts, the conclusion also follows directly from \cite[Theorem~2.1(1)]{Popa-14}.
See \cite[Theorem~15.2.3]{SS-08-book} for the absence of separable masas in ultrapowers of separable type $\mathrm{II}_1$ factors.

\begin{lemma}\label{lemma saturation-masa}
Let $\mathcal M$ be a countably quantifier-free saturated type $\mathrm{II}_1$ factor.
Then for every separable abelian von Neumann subalgebra $\mathcal A\subseteq\mathcal M$, the relative commutant $\mathcal A'\cap\mathcal M$ is nonseparable.
In particular, $\mathcal M$ contains no separable masa.
\end{lemma}

\begin{proof}
Suppose that $\mathcal B=\mathcal A'\cap\mathcal M$ is separable.
Choose $2$-norm dense sequences $\{a_n\}_{n=1}^\infty$ and $\{b_n\}_{n=1}^\infty$ in the closed unit balls of $\mathcal A$ and $\mathcal B$, respectively.
Let $\mathcal D$ be a masa of $\mathcal M$ containing $\mathcal A$.
Since $\mathcal D$ is diffuse, we may choose a Haar unitary operator $h\in\mathcal D\subseteq\mathcal B$.
For a contraction $x\in\mathcal M$, consider the quantifier-free conditions
\begin{equation*}
	\|x\|_2=1,
	\qquad
	\|[x,a_n]\|_2=0,
	\qquad
	\tau(xb_n^*)=0
	\qquad(n\geqslant1).
\end{equation*}
The powers $\{h^k\}_{k=1}^\infty$ commute with $\mathcal A$ and have $2$-norm one.
Since they are orthonormal in $L^2(\mathcal M)$, we have $\tau(h^kb_n^*)\to0$ as $k\to\infty$ for every $n\geqslant 1$.
Thus, every finite subfamily of these conditions is approximately satisfiable.
By countable quantifier-free saturation, there is a contraction $x\in\mathcal M$ satisfying all the conditions.
The commutation conditions give $x\in\mathcal B$, whereas the trace conditions imply that $x$ is orthogonal to $\mathcal B$.
Hence $x=0$, contradicting $\|x\|_2=1$.
Therefore, $\mathcal A'\cap\mathcal M$ is nonseparable.
In particular, a separable masa $\mathcal A$ would satisfy $\mathcal A'\cap\mathcal M=\mathcal A$, contradicting the first assertion.
\end{proof}

We recall Popa's intertwining relation
\cite[Theorem~2.1 and Corollary~2.3]{Popa-06};
see also \cite[Theorem~2.1]{BDIP-24}.
This will be used to locate subfactors inside the components of a free product.

\begin{definition}\label{def intertwine}
Let $\mathcal M$ be a type $\mathrm{II}_1$ factor and let $p\in\mathcal M$ be a nonzero projection.
For $\mathcal P\subseteq p\mathcal M p$ and $\mathcal B\subseteq\mathcal M$, write $\mathcal P\prec_\mathcal M\mathcal B$ if there are nonzero projections $e\in\mathcal P$, $f\in\mathcal B$, a normal $*$-homomorphism $\theta\colon e\mathcal P e\to f\mathcal B f$ with $\theta(e)=f$, and a nonzero partial isometry $v\in f\mathcal M e$ satisfying $\theta(x)v=vx$ for every $x\in e\mathcal Pe$.
\end{definition}

Let $\mathcal M=\mathcal M_1*\mathcal M_2$, where $\mathcal M_1$ and $\mathcal M_2$ are type $\mathrm{II}_1$ factors.
For $0<\rho<1$, the \emph{radial map} $m_\rho\colon\mathcal M\to\mathcal M$ is determined by
\begin{equation*}
	m_\rho(1)=1,\qquad
	m_\rho(x_1x_2\cdots x_n)=\rho^n x_1x_2\cdots x_n,
\end{equation*}
where $x_k\in\mathcal M_{i_k}$, $\tau(x_k)=0$, and $i_k\ne i_{k+1}$.
By \cite[Section~3.1]{BDIP-24}, this prescription extends to a normal unital trace-preserving completely positive map such that
\begin{equation*}
	\lim_{\rho\to1}\|m_\rho(x)-x\|_2=0\qquad (x\in\mathcal M).
\end{equation*}
Orthogonality of the word-length spaces gives
\begin{equation}\label{equ monotone}
	\|m_\rho(x)\|_2\leqslant\|m_\eta(x)\|_2\leqslant\|x\|_2
	\qquad(0<\rho\leqslant\eta<1).
\end{equation}
Let $p\in\mathcal M$ be a nonzero projection and let $\mathcal P\subseteq p\mathcal M p$ be a von Neumann subalgebra.
By the intertwining criterion in \cite[Theorem~3.2]{BDIP-24}, $\mathcal P\prec_\mathcal M\mathcal M_1$ or $\mathcal P\prec_\mathcal M\mathcal M_2$ if and only if there exists $0<\rho<1$ such that
\begin{equation*}
	\inf_{u\in\mathcal U(\mathcal P)}\|m_\rho(u)\|_2>0.
\end{equation*}
We next show that a type $\mathrm{II}_1$ subfactor without separable masas must intertwine into one of the two free-product components.

\begin{lemma}\label{lem binary}
Let $\mathcal M=\mathcal M_1*\mathcal M_2$, where $\mathcal M_1$ and $\mathcal M_2$ are type $\mathrm{II}_1$ factors.
Then either $\mathcal P\prec_\mathcal M\mathcal M_1$ or $\mathcal P\prec_\mathcal M\mathcal M_2$ for every type $\mathrm{II}_1$ subfactor $\mathcal P\subseteq\mathcal M$ without separable masas.
\end{lemma}

\begin{proof}
Suppose that $\mathcal P\nprec_\mathcal M\mathcal M_i$ for $i=1,2$.
Start with $\mathcal A_0=\mathbb C1$ and let $\rho_n=1-2^{-n}$.
For a finite-dimensional abelian von Neumann subalgebra $\mathcal A_{n-1}\subseteq\mathcal P$, we write
\begin{equation*}
	\mathcal P_n
	=\mathcal A_{n-1}'\cap\mathcal P
	=\bigoplus_{e~\text{an atom of}~\mathcal A_{n-1}}e\mathcal Pe.
\end{equation*}
Then $\mathcal P_n\nprec_\mathcal M\mathcal M_i$ for $i=1,2$.
Indeed, if $\mathcal P_n\prec_\mathcal M\mathcal M_i$, then $e\mathcal P e\prec_\mathcal M\mathcal M_i$ for some atom $e$ of $\mathcal A_{n-1}$, and hence $\mathcal P\prec_\mathcal M\mathcal M_i$, a contradiction.
According to \cite[Theorem~3.2]{BDIP-24} and norm density of finite-spectrum unitary operators, we can choose a finite-spectrum unitary operator $u_n\in\mathcal P_n$ such that $\|m_{\rho_n}(u_n)\|_2<2^{-n}$.
Then $\mathcal A_n=W^*(\mathcal A_{n-1},u_n)$ is finite-dimensional and abelian.
Let $\mathcal A$ be the separable abelian von Neumann algebra generated by $\bigcup_{n=1}^\infty\mathcal A_n$.
By \eqref{equ monotone}, we have $\lim_{n\to\infty}\|m_\rho(u_n)\|_2=0$ for every $0<\rho<1$.
It follows from \cite[Theorem~3.2]{BDIP-24} that $\mathcal A\nprec_\mathcal M\mathcal M_i$ for $i=1,2$.
Consequently, $\mathcal A'\cap\mathcal M$ is separable by \cite[Theorem~3.1]{BDIP-24}.
Let $\mathcal D$ be a masa of $\mathcal P$ containing $\mathcal A$.
Since $\mathcal D\subseteq\mathcal A'\cap\mathcal M$, the algebra $\mathcal D$ is separable, contradicting the hypothesis.
\end{proof}

For an irreducible type $\mathrm{II}_1$ subfactor, intertwining into a free-product component implies unitary containment in that component.
We include a short proof of this standard consequence of \cite[Theorem~1.1]{IPP-08}.

\begin{lemma}\label{lem unitary}
Let $\mathcal M=\mathcal M_1*\mathcal M_2$, where $\mathcal M_1$ and $\mathcal M_2$ are type $\mathrm{II}_1$ factors.
Suppose that $\mathcal P\subseteq\mathcal M$ is an irreducible type $\mathrm{II}_1$ subfactor.
If $\mathcal P\prec_\mathcal M\mathcal M_1$, then $u\mathcal Pu^*\subseteq\mathcal M_1$ for some unitary operator $u\in\mathcal U(\mathcal M)$.
\end{lemma}

\begin{proof}
Choose $e,f,\theta,v$ as in \Cref{def intertwine}.
Since $\mathcal P\subseteq\mathcal M$ is irreducible, we have $v^*v\in(e\mathcal Pe)'\cap e\mathcal Me=\mathbb Ce$, and hence $v^*v=e$.
Since $\theta(e\mathcal P e)$ is diffuse, by applying \cite[Theorem~1.1]{IPP-08}, we obtain
\begin{equation*}
	g:=vv^*\in f\mathcal M_1 f,\qquad v(e\mathcal P e)v^*\subseteq g\mathcal M_1 g.
\end{equation*}
Choose a projection $e_0\in e\mathcal Pe$ with $\tau(e_0)=1/n$ for some integer $n\geqslant 1$.
Replacing the triple $(e,v,g)$ by $(e_0,ve_0,ve_0v^*)$, respectively, we may assume $\tau(e)=\tau(g)=1/n$.
Let $\{e_{ij}\}_{1\leqslant i,j\leqslant n}$ and $\{g_{ij}\}_{1\leqslant i,j\leqslant n}$ be systems of matrix units in $\mathcal P$ and $\mathcal M_1$, respectively, such that $e_{11}=e$ and $g_{11}=g$.
Then $u=\sum_{j=1}^n g_{j1}ve_{1j}$ is a unitary operator in $\mathcal M$ such that
\begin{equation*}
	uxu^*=\sum_{i,j=1}^n g_{i1}v(e_{1i}xe_{j1})v^*g_{1j}\in\mathcal M_1\qquad (x\in\mathcal P).
\end{equation*}
This completes the proof.
\end{proof}

We extend the preceding lemmas to free products over arbitrary index sets.

\begin{proposition}\label{prop arbitrary}
Let $\mathcal N=*_{j\in J}\mathcal N_j$, where $(\mathcal N_j)_{j\in J}$ is a family of type $\mathrm{II}_1$ factors.
Suppose that $\mathcal P\subseteq\mathcal N$ is an irreducible type $\mathrm{II}_1$ subfactor without separable masas.
Then $u\mathcal Pu^*\subseteq\mathcal N_j$ for some $j\in J$ and $u\in\mathcal U(\mathcal N)$.
\end{proposition}

\begin{proof}
For finite $J$, the assertion follows by induction on $|J|$ using \Cref{lem binary,lem unitary}.
Suppose next that $J=\mathbb N$, and write
\begin{equation*}
	\mathcal A_n=*_{j=1}^n\mathcal N_j,
	\qquad
	\mathcal B_n=*_{j=n+1}^\infty\mathcal N_j.
\end{equation*}
If some unitary operator conjugates $\mathcal P$ into some $\mathcal A_n$, then the finite case applies.
Otherwise, \Cref{lem binary,lem unitary} applied to $\mathcal N=\mathcal A_n*\mathcal B_n$ give a sequence $\{u_n\}_{n=1}^\infty$ of unitary operators in $\mathcal N$ such that
\begin{equation*}
	u_n\mathcal Pu_n^*\subseteq\mathcal B_n
	\qquad(n\geqslant1).
\end{equation*}
Choose separable von Neumann subalgebras $\mathcal Q_j\subseteq\mathcal N_j$ such that the von Neumann algebra $\mathcal Q$ generated by $\{\mathcal Q_j\}_{j=1}^\infty$ contains every $u_n$.
It is clear that $\mathcal Q=*_{j=1}^\infty\mathcal Q_j$ and
\begin{equation*}
	\mathcal P\subseteq u_n^*\mathcal B_nu_n\subseteq\mathcal Q\vee\mathcal B_n
	\qquad(n\geqslant1).
\end{equation*}
Let $x\in\bigcap_{n=1}^\infty(\mathcal Q\vee\mathcal B_n)$.
Since $\mathcal Q\vee\mathcal B_n=\bigl(*_{j=1}^n\mathcal Q_j\bigr)*\mathcal B_n$, freeness gives
\begin{equation*}
	E_{\mathcal A_n}(x)\in *_{j=1}^n\mathcal Q_j\subseteq\mathcal Q.
\end{equation*}
Since $\{\mathcal A_n\}_{n=1}^\infty$ is increasing with $\mathcal N=\bigvee_{n=1}^\infty\mathcal A_n$, it follows that $E_{\mathcal A_n}(x)\to x$ in the strong-operator topology.
Thus, $x\in\mathcal Q$.
Consequently, we have
\begin{equation*}
	\mathcal P\subseteq\mathcal Q=\bigcap_{n=1}^\infty(\mathcal Q\vee\mathcal B_n).
\end{equation*}
Since $\mathcal Q$ is separable, $\mathcal P$ is separable, contradicting the hypothesis.

Finally, let $J$ be uncountable.
Choose a Haar unitary $h\in\mathcal P$.
Since every element of $\mathcal N$ belongs to a free subproduct over at most countably many indices, there exists a countable set $J_0\subseteq J$ such that $h\in*_{j\in J_0}\mathcal N_j$.
Write
\begin{equation*}
	\mathcal N=\mathcal C*\mathcal D,
	\qquad
	\mathcal C=*_{j\in J_0}\mathcal N_j,
	\qquad
	\mathcal D=*_{j\in J\setminus J_0}\mathcal N_j.
\end{equation*}
By \Cref{lem binary,lem unitary}, there is a unitary operator $v\in\mathcal U(\mathcal N)$ such that $v\mathcal Pv^*\subseteq\mathcal C$ or $v\mathcal Pv^*\subseteq\mathcal D$.
Since $W^*(h)\subseteq\mathcal P\cap\mathcal C$ is diffuse, \cite[Theorem~1.1]{IPP-08} excludes the second alternative, and hence $v\mathcal Pv^*\subseteq\mathcal C$.
This inclusion remains irreducible and $v\mathcal Pv^*$ has no separable masa.
Applying the preceding cases inside $\mathcal C$ gives $j\in J_0$ and $w\in\mathcal U(\mathcal C)$ such that
\begin{equation*}
	wv\mathcal Pv^*w^*\subseteq\mathcal N_j.
\end{equation*}
We complete the proof by taking $u=wv$.
\end{proof}

Now we are ready to prove our first theorem.

\begin{proof}[Proof of \Cref{thm free}]
Identify the two free products through $\Phi$ and denote the common algebra by $\mathcal M$.
Clearly, the components $\mathcal M_i$ and $\mathcal N_j$ are irreducible in $\mathcal M$.
By \cref{prop arbitrary}, there are maps $\alpha\colon I\to J$ and $\beta\colon J\to I$ and unitary operators $u_i,v_j\in\mathcal M$ such that
\begin{equation*}
	u_i\mathcal M_iu_i^*\subseteq\mathcal N_{\alpha(i)},
	\qquad
	v_j\mathcal N_jv_j^*\subseteq\mathcal M_{\beta(j)}.
\end{equation*}
Then $w_i\mathcal M_iw_i^*\subseteq\mathcal M_{\beta(\alpha(i))}$, where $w_i=v_{\alpha(i)}u_i$.
By applying \cite[Theorem~1.1]{IPP-08}, we have $\beta(\alpha(i))=i$ and $w_i\in\mathcal U(\mathcal M_i)$.
It follows that
\begin{equation*}
	\mathcal M_i=w_i\mathcal M_iw_i^*
	\subseteq v_{\alpha(i)}\mathcal N_{\alpha(i)}v_{\alpha(i)}^*
	\subseteq\mathcal M_i.
\end{equation*}
It follows that $u_i\mathcal M_iu_i^*=\mathcal N_{\alpha(i)}$.
Similarly, $\alpha\beta=\operatorname{id}_J$.
Thus, $\alpha$ is a bijection, and taking $\sigma=\alpha$ proves existence.
If two different $\mathcal N$ components were unitarily conjugate to the same $\mathcal M_i$, they would be unitarily conjugate to each other, contradicting \cite[Theorem~1.1]{IPP-08}.
This proves uniqueness.
\end{proof}

We end this section with the following example.

\begin{example}\label{eg corner}
Let $\mathcal Q$ be a type $\mathrm{II}_1$ factor without separable masas.
Let $\alpha_j=2^{-j}$ and define
\begin{equation*}
	\mathcal M=\prod_{j=1}^\infty\mathcal Q^{\alpha_j},
	\qquad
	\tau((x_j))
	=\sum_{j=1}^\infty\alpha_j\tau_{\mathcal Q^{\alpha_j}}(x_j),
\end{equation*}
where $\mathcal Q^t$ denotes the usual amplification for $t>0$.
Then every nonzero corner of $\mathcal M$ contains no separable masa.
Let $\mathcal D\subseteq\mathcal M$ be the algebra of scalar sequences equipped with the induced trace:
\begin{equation*}
	\mathcal D=\prod_{j=1}^\infty\mathbb C,
	\qquad
	\tau((\lambda_j))
	=\sum_{j=1}^\infty\alpha_j\lambda_j.
\end{equation*}
Since every atom of $\mathcal D$ has trace at most $1/2$ and $\sum_{j=1}^\infty\alpha_j^2=1/3$, Dykema's free-product formulas \cite[Section~1]{Dyk-02} give
\begin{equation*}
	\mathcal D^{*n}\cong\mathcal L(\mathbb F_{2n/3})
	\qquad(n\geqslant2).
\end{equation*}
By \cite[Fact~4.2]{BDIP-24} and \cite[Proposition~3.1]{Dyk-02}, for every $n\geqslant 2$, we have
\begin{equation*}
	\mathcal M^{*n}
	\cong
	(\mathcal D^{*n})
	\underset{(k,j)\in\{1,\ldots,n\}\times\mathbb N}{*}
	[\alpha_j,\mathcal Q^{\alpha_j}],
\end{equation*}
where the right-hand side is a free subproduct in Dykema's notation.
The free group factors have recently been shown to be isomorphic; see \cite[Corollary~4.2]{Shl-26}.
We may therefore apply \cite[Theorem~5.6]{Dyk-02} to obtain
\begin{equation*}
	\mathcal M^{*n}\cong
	\mathcal L(\mathbb F_{2n/3})*\left(*_{(k,j)\in\{1,\ldots,n\}\times\mathbb N}(\mathcal Q^{\alpha_j})^{1/\alpha_j}\right)
	\cong
	\mathcal L(\mathbb F_\infty)*\left(*_{k=1}^\infty\mathcal Q\right).
\end{equation*}
Thus, all the finite free powers $\mathcal M^{*n}$ for $n\geqslant2$ are isomorphic.
\end{example}

\section{The tensor product factorization}

We will prove \Cref{thm tensor} in this section.
Let $\mathcal M=\mathcal M_1\otimes\mathcal M_2$, where $\mathcal M_1$ and $\mathcal M_2$ are type $\mathrm{II}_1$ factors.
Identify
\begin{equation*}
	L^2(\mathcal M)=\mathcal H_1\otimes\mathcal H_2,
	\qquad
	\mathcal H_1=L^2(\mathcal M_1),
	\qquad
	\mathcal H_2=L^2(\mathcal M_2).
\end{equation*}
For every $\xi\in\mathcal H_1\otimes\mathcal H_2$, its \emph{injective tensor norm} \cite{JK-15} is defined by
\begin{equation*}
	\|\xi\|_{\mathrm{inj}}
	=\sup_{\substack{\eta\in\mathcal H_1,\zeta\in\mathcal H_2\\\|\eta\|=\|\zeta\|=1}}
	|\langle\xi,\eta\otimes\zeta\rangle|.
\end{equation*}
A \emph{symmetry} is a self-adjoint unitary operator.
The following lemma is prepared for \Cref{lem separation}.

\begin{lemma}\label{lem small}
Let $\mathcal M=\mathcal M_1\otimes\mathcal M_2$, where $\mathcal M_1$ and $\mathcal M_2$ are type $\mathrm{II}_1$ factors.
Suppose that $\mathcal N\subseteq\mathcal M$ is a type $\mathrm{II}_1$ subfactor with $\mathcal N\nprec_{\mathcal M}\mathcal M_i$ for $i=1,2$.
If $\mathcal D\subseteq\mathcal N$ is a finite-dimensional von Neumann subalgebra, then for every $\varepsilon>0$, there exists a symmetry $s\in\mathcal D'\cap\mathcal N$ such that $E_{\mathcal D}(s)=0$ and $\|s\|_{\mathrm{inj}}<\varepsilon$.
\end{lemma}

\begin{proof}
Enlarging $\mathcal D$ if necessary, we may assume that its minimal central projections $\{z_k\}_{k=1}^m$ satisfy $\tau(z_k)^{1/2}<\varepsilon/2$ for every $1\leqslant k\leqslant m$.
Let $\mathcal Q=\mathcal D'\cap\mathcal N$.
Then
\begin{equation*}
	E_{\mathcal D}(x)
	=\sum_{k=1}^m
   \frac{\tau(z_kx)}{\tau(z_k)}z_k\qquad(x\in\mathcal Q).
\end{equation*}
Moreover, the hypothesis gives $\mathcal Q\nprec_{\mathcal M}\mathcal M_i$ for $i=1,2$.
For $1\leqslant k\leqslant m$, we choose a system of matrix units $\{e_{ij}^{(k)}\}_{1\leqslant i,j\leqslant2}$ in $z_k\mathcal Q$ with $e_{11}^{(k)}+e_{22}^{(k)}=z_k$.
Let
\begin{equation*}
	d_k=u_ke_{12}^{(k)}+e_{21}^{(k)}u_k^*,
\end{equation*}
where $u_k\in\mathcal U(e_{11}^{(k)}\mathcal Qe_{11}^{(k)})$ will be chosen later.
Let $s=\sum_{k=1}^md_k$.
Then $s$ is a symmetry in $\mathcal Q$ and $E_{\mathcal D}(s)=0$.

Let $\delta=\varepsilon/(6m)$.
Next we will construct increasing finite-dimensional subspaces $V_{i,k}\subseteq\mathcal M_i$, starting with $V_{i,0}=\{0\}$, for $i=1,2$.
Suppose that $V_{i,k-1}$ have been constructed for some $1\leqslant k\leqslant m$, and let $P_i$ be the orthogonal projection from $L^2(\mathcal M_i)$ onto $V_{i,k-1}$.
We may choose $u_k\in\mathcal U(e_{11}^{(k)}\mathcal Qe_{11}^{(k)})$ such that
\begin{equation*}
	\|(P_1\otimes 1)d_k\|_2<\delta,
	\qquad
	\|(1\otimes P_2)d_k\|_2<\delta.
\end{equation*}
Indeed, if $\{a_j\}_{j=1}^N$ is an orthonormal basis of $V_{1,k-1}$, then
\begin{equation*}
	\|(P_1\otimes 1)d_k\|_2^2
	=\sum_{j=1}^N
   \|E_{\mathcal M_2}((a_j^*\otimes1)d_k)\|_2^2,
\end{equation*}
and
\begin{equation*}
	E_{\mathcal M_2}((a_j^*\otimes1)d_k)
	=E_{\mathcal M_2}((a_j^*\otimes1)u_ke_{12}^{(k)})
	+E_{\mathcal M_2}(u_ke_{12}^{(k)}(a_j\otimes1))^*.
\end{equation*}
The same argument applies to $V_{2,k-1}$.
Thus, the existence of such $u_k$ is guaranteed by \cite[Theorem~2.1 and Corollary~2.3]{Popa-06}.

Choose $\eta_k$ in the algebraic tensor product $\mathcal M_1\odot\mathcal M_2$ such that $\|d_k-\eta_k\|_2<\delta$.
Adjoin its coordinates to $V_{i,k-1}$ to obtain $V_{i,k}$.
Let $\xi_k$ be the orthogonal projection of $d_k$ onto
\begin{equation*}
	(V_{1,k}\ominus V_{1,k-1})\otimes(V_{2,k}\ominus V_{2,k-1}).
\end{equation*}
Then $\|d_k-\xi_k\|_2<3\delta$ and $\|\xi_k\|_2\leqslant\|d_k\|_2=\tau(z_k)^{1/2}$.
By the choice of $\{\xi_k\}_{k=1}^m$, we have
\begin{equation*}
	\left\|\sum_{k=1}^m\xi_k\right\|_{\mathrm{inj}}
	=\max_{1\leqslant k\leqslant m}\|\xi_k\|_{\mathrm{inj}}
	\leqslant\max_{1\leqslant k\leqslant m}\tau(z_k)^{1/2}
	<\varepsilon/2.
\end{equation*}
It follows that
\begin{equation*}
	\|s\|_{\mathrm{inj}}
	\leqslant\left\|\sum_{k=1}^m\xi_k\right\|_{\mathrm{inj}}
	+\sum_{k=1}^m\|d_k-\xi_k\|_2<\frac{\varepsilon}{2}+3m\delta
	=\varepsilon.
\end{equation*}
This completes the proof.
\end{proof}

We next iterate \Cref{lem small} to obtain commuting independent symmetries with a separation property on $L^2(\mathcal M)$.
The following lemma is the tensor product analogue of \cite[Lemma~2.2]{Ma-26}.

\begin{lemma}\label{lem separation}
Let $\mathcal M=\mathcal M_1\otimes\mathcal M_2$, where $\mathcal M_1$ and $\mathcal M_2$ are type $\mathrm{II}_1$ factors.
Suppose that $\mathcal N\subseteq\mathcal M$ is a type $\mathrm{II}_1$ subfactor with $\mathcal N\nprec_{\mathcal M}\mathcal M_i$ for $i=1,2$.
Then there exists a sequence of commuting symmetries $\{s_n\}_{n=1}^\infty$ in $\mathcal N$ such that
\begin{enumerate}
\item[$(1)$] $\tau(s_n)=0$ for $n\geqslant1$;
\item[$(2)$] the von Neumann algebras $W^*(s_n)$ are independent;
\item[$(3)$] for every vector $\xi\in L^2(\mathcal M)$, we have
\begin{equation*}
	\lim_{\substack{\min\{m,n\}\to\infty\\m\ne n}}\|\xi s_n-s_m\xi\|_2=\sqrt2\,\|\xi\|_2.
\end{equation*}
\end{enumerate}
\end{lemma}

\begin{proof}
Start with a trace-zero symmetry $s_1\in\mathcal N$, and let $r_0=1$.
Suppose that the $\{s_j\}_{j=1}^n$ and $\{r_j\}_{j=0}^{n-1}$ have been chosen.
Choose an integer $r_n\geqslant r_{n-1}$ and a vector $\eta_n\in\mathcal M_1\odot\mathcal M_2$ that is a sum of at most $r_n$ simple tensors such that
\begin{equation*}
	\|s_n-\eta_n\|_2<2^{-n},
	\qquad
	\|\eta_n\|_2=1.
\end{equation*}
Since the commuting symmetries $\{s_j\}_{j=1}^n$ generate a finite-dimensional von Neumann subalgebra $\mathcal D_n\subseteq\mathcal N$, by \Cref{lem small}, there exists a symmetry $s_{n+1}\in\mathcal D_n'\cap\mathcal N$ such that
\begin{equation*}
	E_{\mathcal D_n}(s_{n+1})=0,
	\qquad
	\|s_{n+1}\|_{\mathrm{inj}}
	<\frac{2^{-n}}{\sqrt{r_n}}.
\end{equation*}
It is routine to verify $(1)$ and $(2)$.

If $\eta\in\mathcal M_1\odot\mathcal M_2$ is a sum of at most $r$ elementary tensors, then the Schmidt decomposition gives
\begin{equation*}
	|\langle\zeta,\eta\rangle|
	\leqslant\sqrt r\,\|\zeta\|_{\mathrm{inj}}\|\eta\|_2\qquad(\zeta\in L^2(\mathcal M)).
\end{equation*}
Let $m>n$.
If $x\in\mathcal M_1\odot\mathcal M_2$ is a sum of $k$ simple tensors, then $x\eta_nx^*$ is a sum of at most $k^2r_n$ simple tensors and $\|x\eta_nx^*\|_2\leqslant\|x\|^2\|\eta_n\|_2\leqslant\|x\|^2$.
Moreover, the construction of $\{s_n\}_{n=1}^\infty$ gives
\begin{equation*}
	\sqrt{r_n}\,\|s_m\|_{\mathrm{inj}}
	<2^{-(m-1)}\sqrt{\frac{r_n}{r_{m-1}}}
	\leqslant2^{-n}.
\end{equation*}
It follows that
\begin{equation*}
	|\tau(s_mxs_nx^*)|
	\leqslant\|x\|^2\|s_n-\eta_n\|_2+k\sqrt{r_n}\,\|s_m\|_{\mathrm{inj}}\|x\eta_nx^*\|_2
	\leqslant2^{-n}(1+k)\|x\|^2.
\end{equation*}
Similarly, $|\tau(s_mxs_nx^*)|\leqslant2^{-m}(1+k)\|x\|^2$ for $m<n$.
It follows that the operator $T_{m,n}\xi=s_m\xi s_n$ is unitary on $L^2(\mathcal M)$ such that
\begin{equation*}
	\lim_{\substack{\min\{m,n\}\to\infty\\m\ne n}}
	\langle x,T_{m,n}x\rangle=0
	\qquad
	(x\in\mathcal M_1\odot\mathcal M_2).
\end{equation*}
Consequently, $T_{m,n}\to0$ in the weak-operator topology as $\min\{m,n\}\to\infty$ with $m\ne n$.
Thus, for every $\xi\in L^2(\mathcal M)$, we have
\begin{equation*}
	\|\xi s_n-s_m\xi\|_2^2
	=\|\xi-T_{m,n}\xi\|_2^2
	=2\|\xi\|_2^2-2\operatorname{Re}\langle\xi,T_{m,n}\xi\rangle
	\to 2\|\xi\|_2^2.
\end{equation*}
This proves $(3)$.
\end{proof}

We now combine \Cref{lem separation} with property \textup{(HC)} and the free group construction in \cite[Proposition~2.3]{Ma-26}.
The resulting orthogonal free group subfactor $\mathcal L(\mathbb F_{\mathfrak c})$ will provide an obstruction to finite Jones index, where $\mathfrak c=2^{\aleph_0}$.

\begin{proposition}\label{prop localization}
Let $\mathcal P$ be a type $\mathrm{II}_1$ factor with property \textup{(HC)}.
Suppose that a subfactor $\mathcal N\subseteq\mathcal P$ admits an embedding $\theta$ into the tensor product $\mathcal M=\mathcal M_1\otimes\mathcal M_2$ of type $\mathrm{II}_1$ factors $\mathcal M_1$ and $\mathcal M_2$ with $\theta(\mathcal N)\nprec_{\mathcal M}\mathcal M_i$ for $i=1,2$.
Then $\mathcal P$ contains a subfactor isomorphic to $\mathcal L(\mathbb F_{\mathfrak c})$ and orthogonal to $\mathcal N$.
\end{proposition}

\begin{proof}
Apply \Cref{lem separation} to $\theta(\mathcal N)$, and denote the resulting symmetries by $\theta(s_n)$, where $s_n\in\mathcal N$.
Let $\mathcal A=W^*(\{s_n\}_{n=1}^\infty)$.
Then the separable diffuse abelian von Neumann algebra $\mathcal A$ is generated by a Haar unitary operator.
By property \textup{(HC)}, every normal trace-preserving automorphism of $\mathcal A$ is implemented by a unitary operator in $\mathcal P$.
The proof of \cite[Proposition~2.3]{Ma-26} applies, with \Cref{lem separation}\textup{(3)} replacing \cite[Lemma~2.2\textup{(3)}]{Ma-26}.
\end{proof}

The orthogonality in \Cref{prop localization} is incompatible with finite Jones index.
Consequently, the embeddings considered below intertwine into a tensor component.

\begin{corollary}\label{cor two-tensor}
Suppose that $\mathcal P_i$ is a type $\mathrm{II}_1$ factor with property \textup{(HC)} and $\mathcal M_i\subseteq\mathcal P_i$ is a subfactor of finite Jones index for $1\leqslant i\leqslant m$.
If there are type $\mathrm{II}_1$ factors $\mathcal A_1$ and $\mathcal A_2$ such that
\begin{equation*}
	\bigotimes_{i=1}^m\mathcal M_i\cong\mathcal A_1\otimes\mathcal A_2,
\end{equation*}
then $m\geqslant 2$ and there are a partition $\{1,2,\ldots,m\}=I_1\sqcup I_2$ into nonempty sets and a scalar $\lambda>0$ such that
\begin{equation*}
	\mathcal A_1\cong\mathcal M_{I_1}^\lambda,
	\qquad
	\mathcal A_2\cong\mathcal M_{I_2}^{1/\lambda},
\end{equation*}
where $\mathcal M_{I_j}=\bigotimes_{i\in I_j}\mathcal M_i$ for $j=1,2$.
\end{corollary}

\begin{proof}
By \Cref{prop localization} and the finite-index assumption, the image of every embedding of $\mathcal M_i$ into a tensor product of two type $\mathrm{II}_1$ factors intertwines into one of the tensor components.
In particular, each $\mathcal M_i$ is prime.
We argue by induction on $m$.
The case $m=1$ is excluded by primeness.
Suppose that $m\geqslant2$, and identify
\begin{equation*}
	\mathcal M=\bigotimes_{i=1}^m\mathcal M_i
	=\mathcal A_1\otimes\mathcal A_2.
\end{equation*}
Let $\mathcal B=\bigotimes_{i=2}^m\mathcal M_i$.
By \Cref{prop localization}, after interchanging $\mathcal A_1$ and $\mathcal A_2$ if necessary, we have $\mathcal M_1\prec_{\mathcal M}\mathcal A_1$.
By \cite[Lemmas~3.1 and~3.3]{Isono-20}, there exist $r>0$ and a finite factor $\mathcal E$ such that
\begin{equation*}
	\mathcal A_1\cong\mathcal M_1^r\otimes\mathcal E,
	\qquad
	\mathcal B\cong\mathcal E\otimes\mathcal A_2^r.
\end{equation*}
If $\mathcal E\cong M_d(\mathbb C)$ for some integer $d\geqslant1$, then
\begin{equation*}
	\mathcal A_1\cong\mathcal M_1^{rd},
	\qquad
	\mathcal A_2\cong\mathcal B^{1/(rd)}.
\end{equation*}
The conclusion follows with $I_1=\{1\}$, $I_2=\{2,\ldots,m\}$, and $\lambda=rd$.

Suppose that $\mathcal E$ is of type $\mathrm{II}_1$.
Applying the induction hypothesis to $\mathcal B\cong\mathcal E\otimes\mathcal A_2^r$, we obtain a partition
\begin{equation*}
	\{2,3,\ldots,m\}=J_1\sqcup J_2
\end{equation*}
into nonempty sets and a scalar $s>0$ such that
\begin{equation*}
	\mathcal E\cong\mathcal M_{J_1}^s,
	\qquad
	\mathcal A_2^r\cong\mathcal M_{J_2}^{1/s}.
\end{equation*}
Consequently, we have
\begin{equation*}
	\mathcal A_1
	\cong\mathcal M_1^r\otimes\mathcal M_{J_1}^s
	\cong\mathcal M_{\{1\}\cup J_1}^{rs},
	\qquad
	\mathcal A_2\cong\mathcal M_{J_2}^{1/(rs)}.
\end{equation*}
The conclusion follows with $I_1=\{1\}\cup J_1$, $I_2=J_2$, and $\lambda=rs$.
This completes the proof.
\end{proof}

We now prove our second theorem.

\begin{proof}[Proof of \Cref{thm tensor}]
We argue by induction on $n$, simultaneously for all $m$.
If $n=1$, then we take $I_1=\{1,2,\ldots,m\}$ and $\lambda_1=1$.
Suppose that $n\geqslant2$.
By \Cref{cor two-tensor}, there exist a partition $\{1,2,\ldots,m\}=I_1\sqcup J$ into nonempty sets and a scalar $\lambda>0$ such that
\begin{equation*}
	\mathcal N_1\cong\mathcal M_{I_1}^\lambda,
	\qquad
	\bigotimes_{j=2}^n\mathcal N_j
	\cong\mathcal M_J^{1/\lambda},
\end{equation*}
where $\mathcal M_J=\bigotimes_{i\in J}\mathcal M_i$.
Let $\widetilde{\mathcal N}_2=\mathcal N_2^\lambda$ and $\widetilde{\mathcal N}_j=\mathcal N_j$ for $3\leqslant j\leqslant n$.
Then
\begin{equation*}
	\mathcal M_J
	\cong\bigotimes_{j=2}^n\widetilde{\mathcal N}_j.
\end{equation*}
By induction, we have $n-1\leqslant|J|$ and there exist a partition $J=I_2\sqcup\cdots\sqcup I_n$ into nonempty sets and positive scalars $\{\mu_j\}_{j=2}^n$ such that
\begin{equation*}
	\widetilde{\mathcal N}_j
	\cong\mathcal M_{I_j}^{\mu_j}
	\quad(2\leqslant j\leqslant n),
	\qquad
	\prod_{j=2}^n\mu_j=1.
\end{equation*}
Define
\begin{equation*}
	\lambda_1=\lambda,
	\qquad
	\lambda_2=\frac{\mu_2}{\lambda},
	\qquad
	\lambda_j=\mu_j\quad(3\leqslant j\leqslant n).
\end{equation*}
Then $\mathcal N_j\cong\mathcal M_{I_j}^{\lambda_j}$ for $1\leqslant j\leqslant n$, and
\begin{equation*}
	\prod_{j=1}^n\lambda_j
	=\lambda\cdot\frac1\lambda\prod_{j=2}^n\mu_j=1.
\end{equation*}
Moreover, $n\leqslant1+|J|\leqslant m$.
This completes the proof.
\end{proof}


\end{document}